\documentclass[reqno]{amsart}
\usepackage{enumerate}
\usepackage{amssymb,url,color, booktabs}
\usepackage{mathrsfs}
\usepackage[nobysame,abbrev]{amsrefs}
\renewcommand{\PrintDOI}[1]{DOI: \href{https://doi.org/#1}{\nolinkurl{#1}}}
\BibSpec{article}{%
+{}{\PrintAuthors} {author}
+{,}{ \textrm} {title}
+{.}{ \textit} {journal}
+{,}{ \textbf} {volume}
+{}{ \parenthesize} {date}
+{,}{ } {pages}
+{.}{ \PrintDOI} {doi}
+{.}{ arXiv:} {eprint}
+{.}{} {transition}
}
\BibSpec{book}{%
+{}{\PrintAuthors} {author}
+{,}{ \textit} {title}
+{,}{ } {edition}
+{.}{ \textrm} {series} 
+{,}{ Vol.} {volume} 
+{.}{ } {publisher}
+{,}{ } {date}
+{,}{ } {pages}
+{.}{ \PrintDOI} {doi}
+{.}{} {transition}
}
\usepackage[hidelinks]{hyperref}
\numberwithin{equation}{section}

\newcommand{\be}{\begin{eqnarray}}
\newcommand{\ee}{\end{eqnarray}}
\newcommand{\ce}{\begin{eqnarray*}}
\newcommand{\de}{\end{eqnarray*}}
\newtheorem{theorem}{Theorem}[section]
\newtheorem{lemma}[theorem]{Lemma}

\newtheorem{remark}[theorem]{Remark}
\newtheorem{definition}[theorem]{Definition}
\newtheorem{proposition}[theorem]{Proposition}
\newtheorem{Examples}[theorem]{Example}
\newtheorem{corollary}[theorem]{Corollary}

\def\nor{|\mspace{-3mu}|\mspace{-3mu}|}

\def\eps{\varepsilon}
\def\e{\mathrm{e}}
\def\supp{\mathrm{supp}}

\def\dif{{\mathord{{\rm d}}}}

\def\min{{\mathord{{\rm min}}}}

\def\bb2{{\boldsymbol{2}}}

\def\={&\!\!=\!\!&}

\def\bx{{\mathbf{x}}}

\def\bE{{\mathbb E}}

\def\bP{{\mathbb P}}

\def\cF{{\mathcal F}}

\def\mB{{\mathbb B}}

\def\mN{{\mathbb N}}

\def\mP{{\mathbb P}}
\def\mQ{{\mathbb Q}}
\def\mR{{\mathbb R}}

\def\mZ{{\mathbb Z}}

\def\sS{{\mathscr S}}

\def\geq{\geqslant}
\def\leq{\leqslant}
\def\<{{\langle}}
\def\>{{\rangle}}

\def\de{\delta}

\def\p{\partial}

\def\iint{\int\!\!\!\int}

\def\bt{\begin{theorem}}
\def\et{\end{theorem}}
\def\bl{\begin{lemma}}
\def\el{\end{lemma}}
\def\br{\begin{remark}}
\def\er{\end{remark}}
\def\bpf{\begin{proof}}
\def\epf{\end{proof}}
\def\bx{\begin{Examples}}
\def\ex{\end{Examples}}
\def\bd{\begin{definition}}
\def\ed{\end{definition}}
\def\bp{\begin{proposition}}
\def\ep{\end{proposition}}
\def\bc{\begin{corollary}}
\def\ec{\end{corollary}}

\def\wt{\widetilde}

\allowdisplaybreaks

\begin{document}

\title[Strong well-posedness of kinetic SDEs]{Strong well-posedness of kinetic SDEs\\ with spatially $1/2$-H\"older drifts}
\author{Zikai Chen and Zimo Hao}

\address{Zikai Chen: School of Mathematics and Statistics, Wuhan University, Wuhan, Hubei, 430072, China, and Department of Mathematics Sciences, Graduate School of Science, Kyoto University, Kyoto, 606-8502, Japan. E-mail: chenzikai2425007282@gmail.com}

\address{Zimo Hao: School of Mathematics and Statistics, Beijing Institute of Technology, Beijing 100081, China,
Email: zmhao@bit.edu.cn}

\thanks{
Zikai Chen is grateful for the financial support of China Scholarship Council (No. 202506270058) and Zimo Hao is grateful for the financial support of NNSFC grants of China (No. 12601259).}

\begin{abstract}
In this paper we establish the strong well-posedness of the kinetic SDE:
$$\dif X_t=V_t\dif t,\qquad \dif V_t=b(X_t,V_t)\dif t+\dif W_t,$$
where $W$ is a standard $d$-dimensional Brownian motion and $b\in C_x^\beta(C_v^\alpha)$ with $\alpha\in[0,1)$, $\beta\in[1/2,1)$ and $3\beta+\alpha\geq2$. In particular, if $b=b(x)$, we only require $b$ to be bounded and $1/2$-H\"older continuous. The proof combines a Krylov-type estimate for spatial dyadic blocks with a weighted energy estimate.
\end{abstract}

\maketitle

\begingroup
\section{Introduction}\label{sec:intro}

We consider the kinetic stochastic differential equation:
\begin{align}\label{eq:sde}
\Biggl\{\begin{aligned} \dif X_t&=V_t\dif t,\\
\dif V_t&=b(X_t,V_t)\dif t+\dif W_t, \end{aligned} \qquad (X_0,V_0)=(x,v)\in\mR^{2d}, 
\end{align}
where $W$ is a $d$-dimensional Brownian motion and $b:\mR^{2d}\to\mR^d$ belongs to the mixed H\"older space $C^\beta_x(C^\alpha_v)$ (see \eqref{eq:mixed-norm} below). Our aim is to obtain the global strong existence and pathwise uniqueness of SDE \eqref{eq:sde} for every initial point.

\subsection{Notation}\label{sec:notation}

We write $\mN_0:=\{0,1,\ldots\}$ and $z=(x,v)\in\mR^{2d}$.
We use $A\lesssim B$ if $A\leq CB$ for some
constant $C>0$, and $A\asymp B$ if $A\lesssim B\lesssim A$.
Subscripts indicate the parameters on which $C$ depends.

For $1\leq p\leq\infty$, we write $\|\cdot\|_p$ for the $L^p$-norm when
the underlying space is clear. In particular, for $f=f(z)$ and $g=g(t,z)$,
\[
 \|f\|_p:=\|f\|_{L^p(\mR^{2d})},\qquad
 \|g\|_p:=\|g\|_{L^p([0,T]\times\mR^{2d})}.
\]
The localized norm $\nor\cdot\nor_p$ is defined in Section~\ref{sec:localized-krylov}.
For a random variable $\xi$, we write $\|\xi\|_{L^p}:=\|\xi\|_{L^p(\Omega)}$.

For $r<0$, we set $C^r:=B^r_{\infty,\infty}$ (see Section~\ref{sec:holder-besov}).
For noninteger $r>0$, $C^r$ denotes the classical bounded H\"older space.
In fact $\|f\|_{C^r}\asymp\|f\|_{B^r_{\infty,\infty}}$ (see \eqref{1121:00} below).
For $n\in\mN_0$, we use the norm
\[
 \|f\|_{C^n}:=\sum_{k=0}^n\|\nabla^k f\|_\infty,\qquad \nabla^0 f:=f.
\]
Here $C^0:=L^\infty$ with no continuity requirement, and for $n\geq1$ we
require bounded continuous derivatives up to order $n$.
Applying these conventions first in $v$ and then in $x$, we denote, for all $\beta,\alpha\in\mR$,
\begin{equation}\label{eq:mixed-norm}
 \|f\|_{\beta,\alpha}:=\|f\|_{C_x^\beta(C_v^\alpha)}.
\end{equation}
In particular, for $0<\beta<1$,
\[
 \|f\|_{\beta,\alpha}
 =\sup_x\|f(x,\cdot)\|_{C_v^\alpha}
 +\sup_{x\ne y}\frac{\|f(x,\cdot)-f(y,\cdot)\|_{C_v^\alpha}}{|x-y|^\beta}.
\]
For time-dependent functions, when there is no ambiguity, we also write
\[
 \|f\|_{\beta,\alpha}:=\|f\|_{L^\infty([0,T];C_x^\beta(C_v^\alpha))}
 =\operatorname*{ess\,sup}_{t\in[0,T]}\|f(t)\|_{\beta,\alpha}.
\]

\subsection{Background and motivation}\label{sec:background}

In the nondegenerate case, strong well-posedness for SDEs with bounded measurable drifts and additive Brownian noise was established by Zvonkin \cite{Zvo74} in one dimension and by Veretennikov \cite{Ver81} in arbitrary dimension. In \cite{Dav07}, Davie showed that for almost every Brownian path, the corresponding integral equation has a unique solution. See also Krylov and R\"ockner \cite{KR05} for SDEs with singular drifts.

For the kinetic SDE \eqref{eq:sde} with bounded measurable $b$, weak well-posedness follows directly from Girsanov's theorem. For time-dependent drifts, a more general result by Chaudru de Raynal and Menozzi \cite{CdRM22} yields weak well-posedness under the condition $b\in L^q([0,T];L^p(\mR^{2d}))$ with subcritical condition $2/q+4d/p<1$. Ren and Zhang \cite{RZ25} considered kinetic SDEs with singular drifts in Kato's class and H\"older continuous diffusion coefficients. They proved weak well-posedness among solutions whose time marginals are absolutely continuous for almost every time. Their Kato class contains $L^q([0,T];L^{p_x}_x(L^{p_v}_v))$ with $2/q+3d/p_x+d/p_v<1$. For recent results in the critical and supercritical regimes,
we refer to \cites{CR26,KJY26}. For kinetic Kolmogorov--Fokker--Planck equations in nondivergence and divergence form, Dong and Yastrzhembskiy \cites{DY22,DY24} obtained global estimates in weighted mixed-norm Lebesgue spaces. See also \cite{HZ26} for Krylov estimates and the Harnack inequality for non-divergence kinetic PDEs. 

Once weak existence is known, by the Yamada--Watanabe theorem \cite{YW71}, it suffices to show pathwise uniqueness. Since the equation is degenerate, the regularizing effect of noise is weaker in the position variable than in the velocity variable. It is therefore natural to ask how much regularity of $b$ is needed in $x$.

Chaudru de Raynal \cite{CdR17} established strong well-posedness for a class of degenerate SDEs whose drift is H\"older continuous with exponent greater than $2/3$ in $x$ and positive exponent in $v$. Wang and Zhang \cite{WZ16} considered drifts which are $2/3$-H\"older--Dini continuous in $x$ and Dini continuous in $v$. See also \cite{WZ15} for degenerate SDEs in Hilbert spaces. Priola \cite{Pri20} proved path-by-path uniqueness in the sense of Davie for \eqref{eq:sde} under the assumption that $b$ is of at most linear growth and locally H\"older continuous with order $\beta\in(2/3,1)$ in $x$ and $\alpha\in(0,1)$ in $v$. More precisely, for almost every Brownian path, the corresponding integral equation has a unique continuous solution for every initial point. Chaudru de Raynal, Honor\'e and Menozzi \cite{CdRHM22} established strong uniqueness for chains of degenerate SDEs.

In the Sobolev setting, Fedrizzi, Flandoli, Priola and Vovelle \cite{FFPV17} constructed a stochastic flow for \eqref{eq:sde} with $b\in L^p_v(H^s_{p,x})$, where $s>2/3$ and $p>6d$. Zhang \cite{Zhang18} proved strong well-posedness for drifts $b\in H_p^{2/3,0}(\mR^{2d})$, $p>2(2d+1)$, with regularity of order $2/3$ in $x$ and no continuity assumption in $v$. More recently, Hao, L\^e and Ling \cite{HLL26} established strong well-posedness under the mixed Besov condition $b\in L^\infty([0,T];\mB^{2,\varepsilon}_{\mathbf p;x,\mathbf a})$, where $\mathbf a=(3,1)$, $\varepsilon>0$, $\mathbf p=(p_x,p_v)\in[2,\infty]^2$ and $3d/p_x+d/p_v<1$. In particular, their result covers bounded drifts which are uniformly H\"older continuous of order $\beta\in(2/3,1)$ in $x$ and $\alpha\in(0,1)$ in $v$. They also obtained a strong convergence rate for a tamed Euler scheme under additional assumptions.

In \cite{HWZ20}, Hao, Wu and Zhang proved Schauder estimates for nonlocal kinetic equations with mixed H\"older spaces $C_x^\beta(C_v^\alpha)$. Related mixed Besov norms were used in \cite{HRZ26} to establish strong well-posedness for kinetic McKean--Vlasov SDEs with singular kernels and in \cite{HJMRZ26} to obtain rates of strong convergence for particle approximations.

For heat kernel estimates of degenerate diffusions, we refer to \cites{CdRMPZ23,DM10}. We also refer to \cites{GRW24,SX20} for Langevin equations and stochastic Hamiltonian systems with singular drifts. See \cites{CHZ26,HZZZ24} for kinetic equations with distributional drifts and \cite{Zhang25} for second-order McKean--Vlasov SDEs with singular kernels. For degenerate McKean--Vlasov SDEs with distributional drifts, see \cite{IPRT26}.

We note that the exponent $2/3$ appears in both the H\"older and Sobolev settings. Can this regularity requirement in $x$ be relaxed for \eqref{eq:sde}? To understand the role of position regularity, we consider a drift of the form $b(x,v)=b_0(x)$. In this case we need to study the time integral of $b_0$ along the position process (see also Catellier and Gubinelli \cite{CG16} for averaging along irregular paths). For simplicity, let $X_t^0=\int_0^t W_s \dif s$. Then for any $h>0$, we have
\begin{equation}\label{eq:free-increment}
 X_{s+h}^0-X_s^0=hW_s+\int_0^h(W_{s+r}-W_s)\dif r.
\end{equation}
Given $W_s$, each component of the increment has variance $h^3/3$. These fluctuations of order $h^{3/2}$ reach a spatial scale $r$ on the time scale $r^{2/3}$, which explains the exponent $2/3$.

However, when estimating a time integral along $X^0$ in $L^2$, we can also average over $W_s$. The term $hW_s$ then contributes $sh^2$ to the variance of the increment. As we shall see in Section~\ref{sec:intuitive}, this additional averaging suggests the exponent $1/2$ for drifts depending only on $x$.

\subsection{Main results}

We assume that
\begin{align}\label{main:ass}
\alpha\in[0,1),\qquad \beta\in[\tfrac12,1),\qquad 3\beta+\alpha\geq2.
\end{align}
Here is our main result.

\begin{theorem}\label{thm:main}
Suppose $b\in C_x^\beta(C_v^\alpha)$ with \eqref{main:ass}. Then the SDE \eqref{eq:sde} admits a global strong solution from every initial point and pathwise uniqueness holds.
\end{theorem}

\begin{remark}
    From the perspective of the Zvonkin transform, the condition $3\beta+\alpha\ge2$ is natural. To show strong well-posedness, which is equivalent to pathwise uniqueness under weak well-posedness, we usually need the estimate $\|\nabla_x\nabla_v u\|_\infty<\infty$, where $u$ is the solution to the following backward kinetic equation:
\begin{align*}
        \p_t u+(\tfrac12\Delta_v+v\cdot\nabla_x)u-\lambda u+b\cdot \nabla_v u+b=0,\quad u(T)=0,\quad t\in[0,T],
    \end{align*}
    where $\lambda\ge0$.
    Morally speaking, the Schauder estimates show that the gains of regularity in $x$ and $v$ are $2/3$ and $2$, respectively. If $b\in C^{\beta}_x(C^\alpha_v)$, then
    $$
u\in C^{\beta+2/3}_x(C^\alpha_v)\cap C^{\beta}_x(C^{\alpha+2}_v).
    $$
    Based on \cite{HWZ20}*{Lemma~4.1(i)}, for any $\theta\in[0,1]$,
    $$
u\in C^{\beta+2\theta/3}_x(C^{\alpha+2(1-\theta)}_v).
    $$
    To ensure that $u\in C^1_x(C^1_v)$, we need $\alpha+2(1-\theta)=1$, which is $\theta=(1+\alpha)/2$. Then we note that
    \begin{align*}
        \beta+\frac23\theta\ge 1\iff 3\beta+\alpha\ge2.
    \end{align*}
\end{remark}
\begin{remark}
At $\beta=2/3$, we can assume $\alpha=0$ and no continuity in velocity is required. That is,
$$
|b(x,v)-b(y,v)|\lesssim |x-y|^{2/3}. 
$$
For $0<\alpha\leq1/2$, we can take $\beta=(2-\alpha)/3$.
\end{remark}

For drifts only depending on $x$, we have the following corollary.

\begin{corollary}\label{cor:position-only}
Suppose $b(x,v)=b_0(x)$, where $b_0:\mR^d\to\mR^d$ is bounded and there is a constant $C>0$ such that
\begin{align}\label{eq:position-only-assumption}
|b_0(x)-b_0(y)|\leq C|x-y|^{1/2},\qquad x,y\in\mR^d.
\end{align}
Then equation \eqref{eq:sde} admits a unique global strong solution from every initial point.
\end{corollary}

\subsection{Intuitive analysis for the regularity on \texorpdfstring{$x$}{x}}\label{sec:intuitive}

By the Yamada--Watanabe theorem, the crucial point for showing strong well-posedness is pathwise uniqueness. Let $Z^i=(X^i,V^i)$, $i=1,2$, be two solutions of \eqref{eq:sde} with the same initial point and Brownian motion, and let $u$ solve \eqref{ep:corrector-equation}. By Zvonkin's transform, we need to consider the stochastic term $\big(\nabla_vu(t,Z_t^1)-\nabla_vu(t,Z_t^2)\big)\dif W_t$. By the mean value formula, the contribution of the position difference to the integrand is formally
$$(X_t^1-X_t^2)\cdot\int_0^1\nabla_x\nabla_vu\big(t,(1-\theta)Z_t^2+\theta Z_t^1\big)\dif\theta.$$
One way to estimate it is to control $\|\nabla_x\nabla_vu\|_\infty$ (see, for instance, \cite{CdRHM22}). However, by Itô's isometry, it is natural to consider the $L^2$-bound of the mixed derivative along a trajectory $Z$. This leads us to compare the terms
$$
 \|\nabla_x\nabla_vu\|_\infty
 \qquad\text{and}\qquad
 \Big(\bE\int_0^T|\nabla_x\nabla_vu(t,Z_t)|^2\dif t\Big)^{1/2}.$$

Fix $T>0$, $\beta\in(0,1)$ and let $e_1=(1,0,\ldots,0)\in\mR^d$. Consider a H\"older function $b_0(x)=b_{0,N}(x)=e_1 N^{-\beta}\e^{iNe_1\cdot x}$ with
\[\sup_{N\ge1} \|b_{0,N}\|_{C^\beta}<\infty.\]
We consider the real and imaginary parts separately. For simplicity, let $u_N$ solve the linear equation:
\[
 \big(\partial_t+\tfrac12\Delta_v+v\cdot\nabla_x\big)u_N=-b_{0,N},\qquad u_N(T)=0.
\]
By Duhamel's formula, we have
\[
 u_N(t,x,v)=e_1N^{-\beta}\int_0^{T-t}
 \e^{iNe_1\cdot(x+sv)}\e^{-N^2s^3/6}\dif s.
\]
Differentiating in $x$ and $v$ and taking $t=v=0$ to attain the supremum, we obtain
\begin{equation}\label{eq:intro-sup}
 \|\nabla_x\nabla_vu_N\|_\infty
 =N^{2-\beta}\int_0^T s\,\e^{-N^2s^3/6}\dif s
 \asymp_T N^{2/3-\beta}.
\end{equation}
Thus a uniform bound in \eqref{eq:intro-sup} requires $\beta\geq2/3$.

On the other hand, applying It\^o's formula to $\nabla_xu_N$ along the kinetic process $Z_t^0:=(X_t^0,W_t)$, we obtain
\[
 \int_0^T\nabla_x\nabla_vu_N(t,Z_t^0)\dif W_t
 =\int_0^T\nabla b_{0,N}(X_t^0)\dif t-\nabla_xu_N(0).
\]
Then by It\^o's isometry, we have
\begin{equation}\label{eq:intro-isometry}
 \bE\int_0^T|\nabla_x\nabla_vu_N(t,Z_t^0)|^2\dif t
 =\bE\Bigl\|\int_0^T\nabla b_{0,N}(X_t^0)\dif t\Bigr\|^2
 -\|\nabla_xu_N(0)\|^2.
\end{equation}
By \eqref{eq:free-increment}, $e_1\cdot(X_{s+h}^0-X_s^0)$ is centered Gaussian with variance $sh^2+h^3/3$. Hence
\begin{equation}\label{1114:00}
 \bE\e^{iN e_1\cdot(X_{s+h}^0-X_s^0)}=\e^{-N^2(sh^2+h^3/3)/2}.
\end{equation}
Expanding the square and using \eqref{1114:00}, we obtain
\[
 I_N:=\bE\Bigl|\int_0^T\e^{iN e_1\cdot X_t^0}\dif t\Bigr|^2
 =2\int_0^T\int_0^{T-s}\e^{-N^2h^2(s+h/3)/2}\dif h\dif s.
\]
Dropping the term $h^3/3$ in the variance gives $I_N\lesssim N^{-1}\int_0^T s^{-1/2}\dif s\lesssim_T N^{-1}$. For the reverse bound, take $N\geq 2/T$ and restrict the integral to $0\leq s\leq T/2$ and $0\leq h\leq 1/N$, where $N^2h^2(s+h/3)\leq T$. Thus $I_N\asymp_T N^{-1}$ and
\[
 \bE\Bigl\|\int_0^T\nabla b_{0,N}(X_t^0)\dif t\Bigr\|^2
 =N^{2(1-\beta)}I_N\asymp_T N^{1-2\beta}.
\]
Since $\|\nabla_xu_N(0)\|_\infty\lesssim_T N^{1/3-\beta}$, we deduce from \eqref{eq:intro-isometry} that
\begin{equation}\label{eq:intro-path}
 \Big(\bE\int_0^T|\nabla_x\nabla_vu_N(t,Z_t^0)|^2\dif t\Big)^{1/2}
 \asymp_T N^{1/2-\beta}.
\end{equation}
For $1/2\leq\beta<2/3$, the quantity in \eqref{eq:intro-path} remains bounded as $N\to\infty$, while the supremum in \eqref{eq:intro-sup} tends to infinity.

\begin{remark}
The calculation above shows that the condition $\beta\geq1/2$ in the Krylov-type estimate \eqref{eq:krylov-estimate} is sharp even for functions depending only on $x$. Indeed, for $N=2^{j+1}$ we have $\mathcal R_j^x\nabla b_{0,N}=\nabla b_{0,N}$ and $\|\nabla b_{0,N}\|_{C^{\beta-1}}\lesssim1$ (see Section~\ref{sec:holder-besov}), whereas the right hand side of \eqref{eq:intro-isometry} tends to infinity for $\beta<1/2$. We believe that the exponent $1/2$ in Corollary~\ref{cor:position-only} is also optimal for pathwise uniqueness in general.
\end{remark}

\subsection{Organization of the paper.}
In Section~\ref{sec:holder-besov} we recall the dyadic decomposition and the definition of mixed Besov spaces. The estimates for the kinetic semigroup in Section~\ref{sec:kinetic-semigroup} are used in Section~\ref{sec:Z} to construct Zvonkin's transformation. In Section~\ref{sec:localized-krylov} we establish a localized Krylov estimate and apply it to the velocity Hessian. In Section~\ref{sec:averaging} we prove a Krylov estimate for spatial dyadic blocks and use it to control the mixed derivative along kinetic processes. Finally, in Section~\ref{sec:proof-main} we use a weighted energy estimate to prove pathwise uniqueness and complete the proof of Theorem~\ref{thm:main}.

\section{Preliminaries}\label{sec:corrector}

In this section, we recall some basic properties about Besov spaces and establish some estimates for the kinetic semigroup, which will be used to construct the Zvonkin transform. Fix $T<\infty$ and parameters as in Theorem~\ref{thm:main}.

\subsection{Block operators and Besov spaces}\label{sec:holder-besov}

Let $\sS(\mR^N)$ be the Schwartz space and $\sS'(\mR^N)$ be its dual,
where $N=d$ or $2d$. We define the Fourier transform:
\[
 \hat f(\zeta)=(2\pi)^{-N/2}\int_{\mR^N}e^{-iz\cdot\zeta}f(z)\dif z,
 \qquad
 \check f(z)=(2\pi)^{-N/2}\int_{\mR^N}e^{iz\cdot\zeta}f(\zeta)\dif\zeta.
\]
Choose a symmetric smooth cutoff $\chi$ on $\mR^d$, equal to $1$ on
$B_1$ and $0$ on $B_2^c$, and set
\[
 \phi_{-1}:=\chi,\qquad
 \phi_j(\xi):=\chi(2^{-j-1}\xi)-\chi(2^{-j}\xi),\quad j\geq0.
\]
For any $f=f(x)$ with $x\in\mR^d$, we define the classical block operator by
$$
\mathcal R_jf:=\cF^{-1}\bigl(\phi_j(\xi)\hat f(\xi)\bigr),\quad j\ge-1.
$$
For $f=f(x,v)$, with dual variables $(\xi,\eta)$, define
\[
 \mathcal R_j^xf:=\cF^{-1}\bigl(\phi_j(\xi)\hat f(\xi,\eta)\bigr),
 \qquad
 \mathcal R_j^vf:=\cF^{-1}\bigl(\phi_j(\eta)\hat f(\xi,\eta)\bigr).
\]
Thus $\mathcal R_j^x$ acts only on $x$ and $\mathcal R_j^v$ acts only on $v$.
For the kinetic anisotropy $a=(3,1)$, set
$\chi_a(\xi,\eta):=\chi(\xi)\chi(\eta)$ and
\[
 \phi_{-1}^a:=\chi_a,\qquad
 \phi_j^a(\xi,\eta):=
 \chi_a(2^{-3(j+1)}\xi,2^{-j-1}\eta)
 -\chi_a(2^{-3j}\xi,2^{-j}\eta),\quad j\geq0.
\]
Define the anisotropic blocks as
\[
 \mathcal R_j^af:=\cF^{-1}(\phi_j^a\hat f),\qquad j\geq-1.
\]
The following Bernstein inequality is standard (see \cite{BCD11}*{Lemmas~2.1--2.2} and \cite{HZZZ24}).
\begin{lemma}
For
$k\in\mN_0$, and $\vartheta\in\{x,v\}$, it holds that
\begin{equation}\label{eq:bernstein-partial}
 \|\nabla_\vartheta^k\mathcal R_j^\vartheta f\|_{\infty}
 \lesssim 2^{jk}
 \|\mathcal R_j^\vartheta f\|_{\infty},\qquad j\geq-1.
\end{equation}
For $j\geq0$, we define $\Delta_x^{-1}\mathcal R_j^x$ by the multiplier
$-|\xi|^{-2}\phi_j(\xi)$. Then for $j\geq0$, $\ell\geq-1$,
and $m,n\in\mN_0$,
\begin{equation}\label{eq:negative-spatial-blocks}
\begin{aligned}
 \|\nabla_x^m\nabla_v^n\mathcal R_j^x\mathcal R_\ell^vf\|_\infty
 &\lesssim 2^{(1-\beta+m)j+(n-\alpha)\ell}
 \|f\|_{\beta-1,\alpha},\\
 \|\Delta_x^{-1}\mathcal R_j^x\mathcal R_\ell^vf\|_\infty
 &\lesssim 2^{-(1+\beta)j-\alpha\ell}
 \|f\|_{\beta-1,\alpha}.
\end{aligned}
\end{equation}
\end{lemma}

For each $\vartheta\in\{x,v,a\}$,
\[
f=\sum_{j\geq-1}\mathcal R_j^\vartheta f
\qquad\text{in }\sS'(\mR^{2d}).
\]
We set 
\begin{equation}\label{wtR}
 \widetilde{\mathcal R}_j^\vartheta:=\sum_{|i-j|\leq2}\mathcal R_i^\vartheta,\qquad \text{where} \quad\mathcal R^\vartheta_j:=0, \quad\forall j\le -2.
\end{equation}
Then by the definition, it is easy to see that
\begin{equation}\label{eq:block-overlap}
 \mathcal R_j^\vartheta=\mathcal R_j^\vartheta\widetilde{\mathcal R}_j^\vartheta,\quad \forall j\ge -1.
\end{equation}
For $j\geq0$ the anisotropic blocks satisfy
\[
 \supp\phi_j^a\subset
 \{(\xi,\eta):c2^j\leq |\xi|^{1/3}+|\eta|\leq C2^j\}.
\]
More precisely, the support of the cutoffs gives
\begin{align}\label{1121:01}
 \mathcal R_j^x\mathcal R_k^a=0\quad\text{if }j>3(k+1),\qquad \mathcal R_\ell^v\mathcal R_k^a=0\quad\text{if }\ell>k+1.
\end{align}

Next, we define the partial sums
\[
 S_j^x:=\sum_{i=-1}^{j-1}\mathcal R_i^x,
 \qquad S_j^v:=\sum_{i=-1}^{j-1}\mathcal R_i^v,\qquad j\geq0.
\]
\begin{definition}
    For $r\in\mR$ and $f\in\sS'(\mR^d)$, we define the Besov space as the space of distributions with finite norm
\[
 \|f\|_{B_{\infty,\infty}^r}
 :=\sup_{j\ge-1}2^{rj}\|\mathcal R_j f\|_{\infty}<\infty.
\]
For $\beta,\alpha\in\mR$ and $f\in\sS'(\mR^{2d})$, we define the mixed Besov norm by
\begin{equation}\label{eq:mixed-block-norm}
 \|f\|_{B_{\infty,\infty}^{\beta,\alpha}}
 :=\sup_{j,\ell\geq-1}
 2^{\beta j+\alpha\ell}\|\mathcal R_j^x\mathcal R_\ell^vf\|_\infty.
\end{equation}
\end{definition}
By the classical characterization of Besov spaces by finite differences (see, for instance, \cite{HZZZ24}*{Theorem~2.7}), we have
\begin{align}\label{1121:00}
    \|f\|_{B_{\infty,\infty}^r}\asymp \|f\|_{C^r},\quad r\notin\mZ.
\end{align}
For $\beta\in(0,1)$, we also have
\begin{align}\label{eq:mixed-block-embedding}
    \|f\|_{B_{\infty,\infty}^{\beta,0}}\lesssim \|f\|_{\beta,0}. 
\end{align}

Applying \eqref{1121:00} in each variable gives the following characterization.

\begin{lemma}
\label{lem:holder-besov-equivalence}
For $\alpha,\beta\ge0$ with $\alpha,\beta\notin \mN_0$, it holds that
\begin{equation}\label{eq:mixed-holder-besov-equivalence}
 \|f\|_{\beta,\alpha}
 \asymp_{d,\alpha,\beta}
 \|f\|_{B_{\infty,\infty}^{\beta,\alpha}}.
\end{equation}
\end{lemma}

Although $C^\beta_x(C^\alpha_v)\subsetneqq B_{\infty,\infty}^{\beta,\alpha}$ for nonnegative integers $\alpha,\beta$, we have the following interpolation inequalities, which can be found in \cite{BCD11}.
\begin{lemma}
    For any $\theta\in(0,1)$, $\alpha_1,\alpha_2,\beta_1,\beta_2\in\mR$ and $\alpha:=\theta\alpha_1+(1-\theta)\alpha_2$, $\beta:=\theta\beta_1+(1-\theta)\beta_2$, it holds that
\begin{equation}\label{eq:besov-integer-interpolation}
 \begin{aligned}
 \|g\|_{\beta,\alpha}
 &\lesssim
 \|g\|_{\beta_1,\alpha}^{\theta}
 \|g\|_{\beta_2,\alpha}^{1-\theta},\\
 \|g\|_{\beta,\alpha}
 &\lesssim
 \|g\|_{\beta,\alpha_1}^{\theta}
 \|g\|_{\beta,\alpha_2}^{1-\theta}.
 \end{aligned}
\end{equation}
\end{lemma}
\begin{remark}
    The key point in the interpolation is that the $\ell^1$ norm can be controlled by the interpolation of $\ell^\infty$ norms. That is, for any $\alpha\in\mR$, $\eps\in(0,1)$ and $f\in B^{\alpha+\eps}_{\infty,\infty}$, 
    $$
\sum_{j\ge-1}2^{\alpha j}\|\mathcal R_j f\|_\infty\lesssim \|f\|_{B^{\alpha-\eps}_{\infty,\infty}}^{\frac12}\|f\|_{B^{\alpha+\eps}_{\infty,\infty}}^{\frac12}.
    $$
   In particular, since for any integer $n\in\mN_0$, $\|\nabla^n f\|_{\infty}\lesssim \sum_{j\ge-1}2^{n j}\|\mathcal R_j f\|_\infty$, we have
    \begin{align*}
        \|\nabla^n f\|_{\infty}\lesssim \|f\|_{B^{n-\eps}_{\infty,\infty}}^{\frac12}\|f\|_{B^{n+\eps}_{\infty,\infty}}^{\frac12}.
    \end{align*}
\end{remark}

\subsection{The kinetic semigroup and its kernel}\label{sec:kinetic-semigroup}

Let $P_s$ be the kinetic semigroup with generator $\Delta_v/2+v\cdot\nabla_x$:
\[ P_sf(x,v)=\bE f\Bigl(x+sv+\int_0^sW_r\dif r,\ v+W_s\Bigr). \]
For $z_i=(x_i,v_i)$, $i=1,2$, write $P_sf(z_1)=\int_{\mR^{2d}}p_s(z_1,z_2)f(z_2)\dif z_2$, where the transition density $p_s$ is given by Kolmogorov \cite{Kol34}:
\begin{equation}\label{eq:kinetic-transition-density}
p_s(z_1,z_2)=c_ds^{-2d}\exp\Bigl(-\frac{|v_2-v_1|^2}{2s} -\frac{6|x_2-x_1-\frac{s}{2}(v_1+v_2)|^2}{s^3}\Bigr).
\end{equation}
If we take $\rho_t(x,v)$ to be the density of the kinetic process $\left(\int_0^t W_s \dif s, W_t\right)$, then
\begin{align}\label{1220:00}
    P_sf=(\Gamma_s\rho_s)*(\Gamma_s f)=\Gamma_s(\rho_s*f),
\end{align}
where for any measurable function $f$ on $\mR^{2d}$,
\begin{align*}
    \Gamma_s f(x,v):=f(\Gamma_s(x,v)):=f(x+sv, v).
\end{align*}
This implies that
\begin{align}\label{1111:01}
    p_s(z_1,z_2)=\rho_s(\Gamma_s z_1-z_2).
\end{align}
In particular, we have
 \begin{align}\label{1111:00}
      \nabla_{x_1}p_h=h^{-1}(\nabla_{v_1}+\nabla_{v_2})p_h.
 \end{align}

By \eqref{1111:01} and the scaling of the Gaussian kernel (see \cite{HLL26}*{(3.3) and (3.5)}), we have the following estimate.
\begin{lemma}\label{ep:gaussian-lemma}
For $s>0$, $i\in\{1,2\}$, $m,n\in\mathbb N_0$, and $1\leq q\leq\infty$,
\begin{equation}\label{eq:kinetic-kernel-derivatives}
\sup_{z_1\in\mR^{2d}}\bigl\|\nabla_{x_i}^m\nabla_{v_i}^n p_s(z_1,z_2)\bigr\|_{L^q(\dif z_2)} \lesssim_{d,m,n,q}s^{-(3m+n)/2-2d(1-1/q)}.
\end{equation}
\end{lemma}

We next establish the following estimates for the kinetic semigroup $P_s$.

\begin{lemma}\label{lem:kinetic-semigroup-estimates}
Let $m,n\in\mN_0$. For $1\leq p\leq q\leq\infty$ and $s>0$,
\begin{equation}\label{ep:gaussian-lp}
\|\nabla_x^m\nabla_v^nP_sf\|_q \lesssim_{d,m,n,p,q}s^{-(3m+n)/2-2d(1/p-1/q)}\|f\|_p.
\end{equation}
Let $\alpha,\beta_1,\beta_2\geq0$ with $m+\beta_1\geq\beta_2$. For $0<s\leq T$,
\begin{equation}\label{eq:semigroup-velocity}
 \|\nabla_x^m\nabla_v^nP_sf\|_{\beta_1,\alpha}
 \lesssim s^{-\frac{3(m+\beta_1-\beta_2)+n+\alpha}{2}}\|f\|_{\beta_2,0}.
\end{equation}
The implicit constant in \eqref{eq:semigroup-velocity} depends only on $d,T$ and the indicated orders.
\end{lemma}

\begin{proof}
First, based on \eqref{1220:00} and \eqref{1111:01}, \eqref{ep:gaussian-lp} follows from \eqref{eq:kinetic-kernel-derivatives}.

For \eqref{eq:semigroup-velocity}, we only consider the case $\alpha,\beta_1\in[0,1)$. For higher orders, we can absorb the integer parts of $\beta_1$ and $\alpha$ into $m$ and $n$.
In the following we divide the proof into three cases: $\alpha,\beta_1\in(0,1)$, $\alpha=0$ and $\beta_1=0$.

{\bf Case 1:} $0<\beta_1,\alpha<1$.
Based on \eqref{1121:01}, with $k_0:=(-1)\vee(j/3-1)\vee(\ell-1)$, we have
\begin{align*}
    \mathcal R_j^x \mathcal R_\ell^v P_sf
=\sum_{k\geq-1}\mathcal R_k^a\mathcal R_j^x \mathcal R_\ell^v P_sf
=\sum_{k\geq k_0}\mathcal R_k^a\mathcal R_j^x\mathcal R_\ell^vP_sf=\sum_{k\geq k_0}\mathcal R_\ell^v\mathcal R_k^aP_s(\mathcal R_j^xf).
\end{align*}
For $0<s\leq T$, by \cite{HZZZ24}*{Lemma~3.1, (3.10)}, for any $\gamma>0$,
\[
\|\mathcal R_k^aP_s g\|_\infty
\leq \|\mathcal R_k^a(\Gamma_s\rho_s)\|_1\|g\|_\infty
\lesssim_\gamma [1\wedge(s2^{2k})^{-\gamma}]\|g\|_\infty,
\]
which implies that
\begin{equation}\label{eq:mixed-semigroup-block}
\begin{aligned}
  \|\mathcal R_j^x\mathcal R_\ell^v P_s f\|_\infty
  &\leq\sum_{k\geq k_0}\|\mathcal R_\ell^v\mathcal R_k^aP_s(\mathcal R_j^xf)\|_\infty
  \lesssim \sum_{k\geq k_0}\|\mathcal R_k^aP_s(\mathcal R_j^x f)\|_\infty\\
  &\lesssim \sum_{k\geq k_0}[1\wedge(s2^{2k})^{-\gamma}]\|\mathcal R_j^xf\|_\infty\\
  &\lesssim \sum_{k\geq k_0}[1\wedge(s2^{2k})^{-\gamma}]2^{-\beta_2 j}\|f\|_{\beta_2,0}.
\end{aligned}
\end{equation}
By \eqref{eq:mixed-holder-besov-equivalence} and Bernstein's inequality \eqref{eq:bernstein-partial}, we have
\begin{align*}
\|\nabla_x^m\nabla_v^nP_sf\|_{\beta_1,\alpha}
&\lesssim \sup_{j,\ell\geq-1}2^{(m+\beta_1)j}2^{(n+\alpha)\ell}
\|\mathcal R^x_j \mathcal R^v_\ell P_sf\|_{\infty}\\
&\lesssim \sup_{j,\ell\geq-1} 2^{(m+\beta_1-\beta_2)j}2^{(n+\alpha)\ell}
\sum_{k\geq k_0}[1\wedge(s2^{2k})^{-\gamma}]\|f\|_{\beta_2,0}\\
&\lesssim \sum_{k\geq-1}2^{(3(m+\beta_1-\beta_2)+n+\alpha)k}
[1\wedge(s2^{2k})^{-\gamma}]\|f\|_{\beta_2,0}\\
&\lesssim s^{-(3(m+\beta_1-\beta_2)+n+\alpha)/2}\|f\|_{\beta_2,0},
\end{align*}
where we used $m+\beta_1\geq\beta_2$ and the same summation argument as in
\cite{HZZZ24}*{proof of Lemma~3.4(ii)} and choose $\gamma>(3(m+\beta_1-\beta_2)+n+\alpha)/2$.

{\bf Case 2:} $\alpha=0$ and $\beta_1>0$. Based on \eqref{ep:gaussian-lp} and \cite{HWZ20}*{Lemma 5.1-(5.7)},
for any $\gamma\geq0$ and $j\geq-1$, we have
\begin{equation}\label{eq:spatial-block-smoothing}
 \|\nabla_v^n\mathcal R_j^xP_sf\|_\infty
 \lesssim 2^{-\gamma j}s^{-(3\gamma+n)/2}\|\mathcal R_j^xf\|_\infty.
\end{equation}
Then by taking $\gamma=m+\beta_1-\beta_2$, we get
\[
\begin{aligned}
 \|\nabla_x^m\nabla_v^nP_sf\|_{\beta_1,0}
 &\lesssim\sup_{j\geq-1}2^{(m+\beta_1)j}\|\nabla_v^n\mathcal R_j^xP_sf\|_\infty\\
 &\lesssim s^{-(3(m+\beta_1-\beta_2)+n)/2}\sup_{j\geq-1}2^{\beta_2j}\|\mathcal R_j^xf\|_\infty\\
 &\lesssim s^{-(3(m+\beta_1-\beta_2)+n)/2}\|f\|_{\beta_2,0}.
\end{aligned}
\]

{\bf Case 3:} $\beta_1=0$. When $\alpha=0$, if $m>\beta_2$, we take
$0<\eps<1\wedge(m-\beta_2)$ and by \eqref{eq:besov-integer-interpolation} obtain
\[
 \|\nabla_x^m\nabla_v^nP_sf\|_\infty
 \lesssim \|\nabla_v^nP_sf\|_{m-\eps,0}^{1/2}
          \|\nabla_v^nP_sf\|_{m+\eps,0}^{1/2}
 \lesssim s^{-(3(m+\beta_1-\beta_2)+n)/2}\|f\|_{\beta_2,0}.
\]
If $m=\beta_2$, noting that $\nabla_x^mP_sf=P_s(\nabla_x^mf)$, by \eqref{ep:gaussian-lp} we have \eqref{eq:semigroup-velocity}.

When $\alpha>0$, applying \eqref{eq:besov-integer-interpolation} again in $v$ with $\theta=\alpha$, we obtain \eqref{eq:semigroup-velocity} and complete the proof.
\end{proof}

For any $T>0$ and $\lambda\geq0$, we define the resolvent operator
\[
 (\mathcal I_\lambda f)(t):=\int_0^{T-t}e^{-\lambda s}P_sf(t+s)\dif s,\qquad 0\leq t\leq T.
\]
It is easy to see that for any bounded measurable function $f$, $\mathcal I_\lambda f$ is a mild solution to the backward kinetic equation:
\begin{align*}
    (\p_t+\tfrac12\Delta_v+v\cdot\nabla_x)\mathcal I_\lambda f-\lambda \mathcal I_\lambda f+f=0, \quad \mathcal I_\lambda f(T)=0. 
\end{align*}
As a corollary of Lemma \ref{lem:kinetic-semigroup-estimates}, we have
\begin{lemma}\label{lem:resolvent-estimates}
Let $m,n\in\mN_0$ and $\alpha,\beta_1,\beta_2\geq0$ satisfy
\[
 m+\beta_1\geq\beta_2,\qquad \rho:=3(m+\beta_1-\beta_2)+n+\alpha<2.
\]
For $\lambda>0$ and $\|f\|_{\beta_2,0}<\infty$,
\begin{equation}\label{ep:corrector-resolvent-bound}
 \|\nabla_x^m\nabla_v^n\mathcal I_\lambda f\|_{\beta_1,\alpha}
 \lesssim \lambda^{-1+\rho/2}\|f\|_{\beta_2,0}.
\end{equation}
For all $\lambda\geq0$ the same estimate holds with $T^{1-\rho/2}$ in place of $\lambda^{-1+\rho/2}$.
\end{lemma}
\begin{proof}
By Lemma~\ref{lem:kinetic-semigroup-estimates}, we have
\[
 \|\nabla_x^m\nabla_v^n\mathcal I_\lambda f\|_{\beta_1,\alpha}\lesssim\|f\|_{\beta_2,0}\int_0^T e^{-\lambda s}s^{-\rho/2}\dif s.
\]
Since $\rho<2$, a change of variables yields the desired estimates. This completes the proof.
\end{proof}

\subsection{The Zvonkin transform}\label{sec:Z}
In this section, we construct the Zvonkin transform to prove pathwise uniqueness (see \cites{HWZ20,CdRHM22,HRZ26,HL26} for instance).
That is, we let $\lambda\ge0$ and consider the following backward kinetic equation
\begin{equation}\label{ep:corrector-equation}
 (\partial_t+\tfrac12\Delta_v+v\cdot\nabla_x)u+b\cdot\nabla_vu-\lambda u=-b,
 \qquad u(T)=0.
\end{equation}

\begin{lemma}\label{lem:corrector-regularity}
Under the assumptions of Theorem~\ref{thm:main}, there exists
$\lambda_0=\lambda_0(d,T,\alpha,\beta,\|b\|_{\beta,\alpha})\geq1$ such that,
for every $\lambda\geq\lambda_0$, \eqref{ep:corrector-equation} has a unique mild solution $u$
with $u,\nabla_vu\in L^\infty([0,T];C_x^\beta(C_v^0))$.
Moreover, for $m,n\in\mN_0$ and $\beta_1,\tilde\alpha\geq0$ satisfying
\[
 m+\beta_1\geq\beta,\qquad \rho:=3(m+\beta_1-\beta)+n+\tilde\alpha<2,
\]
we have
\begin{equation}\label{ep:corrector-regularity}
 \|\nabla_x^m\nabla_v^nu\|_{\beta_1,\tilde\alpha}
 \lesssim\lambda^{-1+\rho/2}\|b\|_{\beta,\alpha}.
\end{equation}
In particular, for $f:=b+b\cdot\nabla_vu$, it holds that
\begin{equation}\label{ep:corrector-source-bound}
 \|f\|_{\beta,0}\leq 2\|b\|_{\beta,0},\qquad
 \|f\|_{\beta,\alpha}\leq 2\|b\|_{\beta,\alpha}.
\end{equation}
\end{lemma}

\begin{proof}
Since the existence and uniqueness argument is standard for linear PDEs, we only show the a priori estimate \eqref{ep:corrector-regularity}.

We first note that 
\[
 u=\mathcal I_\lambda f,\qquad f=b+b\cdot\nabla_v u.
\]
By Lemma~\ref{lem:resolvent-estimates}, for $\eta\in\{0,\alpha\}$, we have
\begin{align}\label{1220:03}
\begin{split}
 \|f\|_{\beta,\eta}&\le \|b\|_{\beta,\eta}+C\|b\|_{\beta,\eta}\|\nabla_v\mathcal I_\lambda f\|_{\beta,\eta}\\
&\le\|b\|_{\beta,\eta}+C\|b\|_{\beta,\eta}\lambda^{-(1-\eta)/2}\|f\|_{\beta,0}
 \leq\|b\|_{\beta,\eta}+\tfrac12\|f\|_{\beta,0}
 \end{split}
\end{align}
for $\lambda_0$ sufficiently large. This gives \eqref{ep:corrector-source-bound}. Then, noting that $u=\mathcal I_\lambda f$, by Lemma~\ref{lem:resolvent-estimates} again, we obtain \eqref{ep:corrector-regularity} and complete the proof.
\end{proof}

By \eqref{ep:corrector-regularity}, there exists a constant $\lambda_0>0$ such that for any $\lambda\ge \lambda_0$,
\begin{equation}\label{ep:corrector-bounds}
 \sup_{t\leq T}\|\nabla_vu(t)\|_{\beta,0}\leq\frac12,\qquad
 \sup_{t\leq T}\|\nabla_xu(t)\|_\infty
 \lesssim\lambda^{-(3\beta-1)/2}\|b\|_{\beta,\alpha}.
\end{equation}
Thus, we define the Zvonkin transform by
\begin{align}\label{1220:02}
\Phi_t(x,v):=(x,v+u(t,x,v)),
\end{align}
which is a $C^1$-diffeomorphism for each $t\in[0,T]$.

\section{Strong well-posedness of the kinetic SDE}\label{sec:wellposedness}

In the proof of Theorem \ref{thm:main}, we will use two types of Krylov estimates to control the derivatives of the Zvonkin transform along kinetic processes. The first one controls the velocity Hessian, and the second one controls the mixed derivative. In this section, we aim to show these two kinds of Krylov estimates. 

Fix $T>0$ and consider the kinetic It\^o process
$\mathsf Z_t=(\mathsf X_t,\mathsf V_t)$ given by
\begin{equation}\label{eq:zero-drift}
 \left\{\begin{aligned}
 \dif\mathsf X_t&=\mathsf V_t\dif t,\\
 \dif\mathsf V_t&=\xi_t\dif t+\dif W_t,
 \end{aligned}\right.
 \qquad \mathsf Z_0=z=(x,v),
\end{equation}
where $\xi$ is progressively measurable and $|\xi_t|\leq c_0$.
Write $\bE_z$ for expectation with initial point $z$ and define the process $Z$ by
\[
 Z_t:=\Gamma_t z+\Big(\int_0^t W_s\dif s,W_t\Big).
\]

\begin{lemma}[Girsanov comparison]\label{lem:girsanov-comparison}
For every $z\in\mR^{2d}$, $1\leq p<\infty$ and nonnegative Borel functional $F$ on $C([0,T];\mR^{2d})$, we have
\begin{equation}\label{eq:girsanov-comparison}
 \big[\bE_z F(\mathsf Z)^p\big]^{1/p}
 \leq e^{c_0^2T/(2p)}\big[\bE_z F(Z)^{2p}\big]^{1/(2p)}.
\end{equation}
\end{lemma}
\begin{proof}
Since $\xi$ is bounded, both random variables
\[
 G_\pm:=\exp\Big(\pm\int_0^T\xi_s\cdot\dif W_s-\tfrac12\int_0^T|\xi_s|^2\dif s\Big)
\]
have mean one. By Girsanov's theorem, $W_t+\int_0^t\xi_s\dif s$ is a Brownian motion under
$\dif\mQ:=G_-\dif\mP$. Thus $\mathsf Z$ under $\mQ$ has the same law as $Z$ under $\mP$.
Then by the Cauchy--Schwarz inequality, we have
\[
 \bE_z F(\mathsf Z)^p
 =\bE_z^{\mQ}\big[G_-^{-1}F(\mathsf Z)^p\big]
 \leq \big(\bE_z^{\mQ}G_-^{-2}\big)^{1/2}
       \big(\bE_z F(Z)^{2p}\big)^{1/2}.
\]
Since $\bE_z^{\mQ}G_-^{-2}=\bE_z G_-^{-1}
=\bE_z[G_+\exp(\int_0^T|\xi_s|^2\dif s)]\leq e^{c_0^2T}$,
we obtain \eqref{eq:girsanov-comparison} and complete the proof.
\end{proof}

\subsection{Krylov estimates for localized \texorpdfstring{$L^p$}{Lp} functions}\label{sec:localized-krylov}

Following Zhang and Zhao \cite{ZZ21}*{Proposition~4.1} (see also \cite{HL26}*{Definition~1.2 and Remark~1.3} and \cite{HRZ26b}*{Section 2.1}), we use the following localized norm for $g=g(t,z)$ on $[0,T]\times\mR^{2d}$
\[
 \nor g\nor_r:=\sup_{a\in\mR^{2d}}\|\mathbf1_{B_1(a)}g\|_{r},\qquad 1<r<\infty.
\]
Since the law of $Z_t$ is centered at $\Gamma_t z$, we localize in transport coordinates and define
$$
\bar g(t,z):=g(t,\Gamma_t z).
$$

The next lemma gives a localized version of Zhang's Krylov estimate
\cite{Zhang18}*{Theorem~4.3} for the process $Z$. See also
\cite{Zhang25}*{Section~5 and Remark~6.6 } and \cite{HRZ26b}*{Proposition 2.1} for related estimates.

\begin{lemma}\label{lem:localized-krylov}
Let $2d+1<q<\infty$. For every Borel function $g$ on $[0,T]\times\mR^{2d}$ with $\nor\bar g\nor_q<\infty$,
\begin{equation}\label{eq:localized-krylov}
 \sup_{z\in\mR^{2d}}\bE_z\int_0^T|g(t,Z_t)|\dif t
 \lesssim_{d,q,T}\nor\bar g\nor_q.
\end{equation}
\end{lemma}
\begin{proof}
By \eqref{eq:kinetic-transition-density}, $\Gamma_{-t}Z_t$ has density $K_t(\cdot-z)$, where
\[
 K_t(x,v):=p_t(0,\Gamma_t(x,v))
 \lesssim t^{-2d}\exp\bigl(-c(|x|^2/t^3+|v|^2/t)\bigr).
\]
Set $c_d:=(2d)^{-1/2}$. Then $\mR^{2d}=\bigcup_{k\in\mZ^{2d}}B_1(c_d k)$. For $q'=q/(q-1)$, the Gaussian bound gives
\[
 \|\mathbf1_{B_1(c_d k)}K\|_{q'}
 \lesssim_{d,q,T} e^{-c_T|c_d k|^2}
 \Big(\int_0^T t^{-2d(q'-1)}\dif t\Big)^{1/q'}<\infty,
\]
provided that $2d(q'-1)<1$. Then, by H\"older's inequality, we have
\[
 \bE_z\int_0^T|g(t,Z_t)|\dif t
 =\int_{[0,T]\times\mR^{2d}}|\bar g(t,z+y)|K_t(y)\dif y\dif t
 \leq \nor\bar g\nor_q\sum_k\|\mathbf1_{B_1(c_d k)}K\|_{q'}
 \lesssim_{d,q,T}\nor\bar g\nor_q.
\]
This proves \eqref{eq:localized-krylov} and completes the proof.
\end{proof}

\begin{remark}\label{rem:transport-shift}
The shift $\bar{g}$ in \eqref{eq:localized-krylov} is necessary.
Indeed, let $d=1$, $n\in\mN$, $z_n=(0,n)$ and $g_n(t,z)=\mathbf1_{B_1(\Gamma_t z_n)}(z)$.
We note that for $a=(a_x,a_v)\in\mR^2$,
$$
\int_0^T\int_{B_1(a)}|g_n(t,z)|^q\dif z\dif t=\int_0^T|B_1(a)\cap B_1((tn,n))|\dif t\lesssim \int_0^T1_{|a_x-tn|\le2}\dif t\lesssim n^{-1},
$$
which implies that $\nor g_n\nor_q\lesssim n^{-1/q}$. However,
\[
 \bE_{z_n}\int_0^T g_n(t,Z_t)\dif t
 =\int_0^T\bP\Big(\Big|\Big(\int_0^t W_s\dif s,W_t\Big)\Big|<1\Big)\dif t>0
\]
is independent of $n$.
\end{remark}

We now apply Lemma~\ref{lem:localized-krylov} to the velocity Hessian of $\mathcal I_\lambda f$.

\begin{lemma}\label{lem:velocity-hessian}
Let $f\in L^\infty([0,T]\times\mR^{2d})$ and $\lambda\geq0$. Then
$\nabla_v^2\mathcal I_\lambda f\in L^r_{\rm loc}([0,T]\times\mR^{2d})$ for every $1<r<\infty$ and satisfies
\begin{equation}\label{eq:localized-velocity-hessian}
 \nor\overline{\nabla_v^2\mathcal I_\lambda f}\nor_r\lesssim_{d,r,T}\|f\|_{\infty}.
\end{equation}
Moreover, for every $1\leq p<\infty$, it holds that
\begin{equation}\label{eq:velocity-energy}
 \sup_{z\in\mR^{2d}}\Big[\bE_z\Big(\int_0^T|\nabla_v^2\mathcal I_\lambda f(t,\mathsf Z_t)|^2\dif t\Big)^p\Big]^{1/p}
 \lesssim_{d,p,T,c_0}\|f\|_{\infty}^2.
\end{equation}
\end{lemma}
\begin{proof}
Fix $a\in\mR^{2d}$ and set $f_a(s,w):=\mathbf1_{B_2(a)}(\Gamma_{-s}w)f(s,w)$.
Since $\det\Gamma_s=1$,
 by \cite{Zhang18}*{Theorem~2.5(ii), (2.22)}, we have
\begin{align}\label{1221:05}
     \|\nabla_v^2\mathcal I_\lambda f_a\|_{r}
 \lesssim_r\|f_a\|_{r}\lesssim_{r,T}\|f\|_\infty.
\end{align}
Moreover, for any $s\in[0,T-t]$, $z\in B_1(a)$ and $\Gamma_{-(t+s)}w\notin B_2(a)$, one sees that
$$
|\Gamma_{t+s}z-w|=|\Gamma_{t+s}(z-\Gamma_{-(t+s)} w)|\geq (1+T)^{-1}|z-\Gamma_{-(t+s)} w|\ge (1+T)^{-1},
$$
which by the definition implies that
\begin{align*}
 |\nabla_v^2\mathcal I_\lambda(f-f_a)(t,\Gamma_t z)|
 &\le \|f\|_\infty\int_0^{T-t}\int_{\mathbb R^{2d}}|((s\nabla_x+\nabla_v)^2 \rho_{s})(\Gamma_{t+s}z-w)|1_{\Gamma_{-(t+s)}w\notin B_2(a)}\dif w\dif s\\
 &\le (1+T)\|f\|_\infty\int_0^{T-t}\int_{\mathbb R^{2d}}|((s\nabla_x+\nabla_v)^2 \rho_{s})(\Gamma_{t+s}z-w)||\Gamma_{t+s}z-w|\dif w\dif s.
\end{align*}
Thus, by the scaling property $\rho_t(x,v)=t^{-2d}\rho_1(t^{-3/2}x,t^{-1/2}v)$, we have
\begin{align*}
    \int_{\mathbb R^{2d}}|((s\nabla_x+\nabla_v)^2 \rho_{s})(\Gamma_{t+s}z-w)||\Gamma_{t+s}z-w|\dif w=\int_{\mathbb R^{2d}}|((s\nabla_x+\nabla_v)^2 \rho_{s})(w)||w|\dif w\lesssim_T s^{-\frac12},
\end{align*}
which gives 
\[
 \sup_{z\in B_1(a)}|\nabla_v^2\mathcal I_\lambda(f-f_a)(t,\Gamma_t z)|
 \lesssim_T \|f\|_\infty\int_0^T s^{-\frac12}\dif s
 \lesssim_T\|f\|_\infty.
\]
Then combining this with \eqref{1221:05}, we obtain \eqref{eq:localized-velocity-hessian}.

Fix $q=2d+2$. By Jensen's inequality, Lemma~\ref{lem:localized-krylov} applied to $g=|\nabla_v^2\mathcal I_\lambda f|^{2p}$ and \eqref{eq:localized-velocity-hessian}, we have
\begin{align*}
 \sup_z\bE_z\Big(\int_0^T|\nabla_v^2\mathcal I_\lambda f(t,Z_t)|^2\dif t\Big)^p
 &\leq T^{p-1}\sup_z\bE_z\int_0^T|\nabla_v^2\mathcal I_\lambda f(t,Z_t)|^{2p}\dif t\\
 &\lesssim_{p,T}\nor\overline{\nabla_v^2\mathcal I_\lambda f} \nor_{2pq}^{2p}
 \lesssim_{p,T}\|f\|_\infty^{2p}.
 \end{align*}
Finally, by Lemma~\ref{lem:girsanov-comparison}, we have \eqref{eq:velocity-energy} and complete the proof.
\end{proof}

\subsection{Krylov estimates in mixed H\"older spaces}\label{sec:averaging}

We recall the dyadic blocks $\mathcal R_j^x$ and $\mathcal R_\ell^v$ from Section~\ref{sec:holder-besov}.

\begin{lemma}\label{lem:Krylov}
Let $(\alpha,\beta)$ satisfy \eqref{main:ass} and let $f\in L^\infty([0,T];C_x^{\beta-1}(C_v^\alpha))$. If $(\alpha,\beta)\neq(1/2,1/2)$, then for every $p\ge1$,
\begin{equation}\label{eq:krylov-estimate}
\sup_{j\geq-1}\sup_{z\in\mR^{2d}} \Big[\bE_z\Big|\int_0^T\mathcal R_j^xf(t,\mathsf Z_t)\dif t\Big|^p\Big]^{1/p}\lesssim_{d,\alpha,\beta,T,c_0,p} \|f\|_{\beta-1,\alpha}.
\end{equation}
Moreover, for all $(\alpha,\beta)$ satisfying \eqref{main:ass}, $0\leq s<t\leq T$ and $j\geq-1$, we have
\[
 \sup_z\Big[\bE_z\Big|\int_0^{t-s}\mathcal R_j^xf(s+r,Z_r)\dif r\Big|^2\Big]^{1/2}
 \lesssim_{d,\alpha,\beta,T}\big(1+(j+2)(t-s)^{1/2}\big)\|f\|_{\beta-1,\alpha}.
\]
\end{lemma}

\begin{proof}
Write
$\kappa_f:=\|f\|_{\beta-1,\alpha}$.
To prove \eqref{eq:krylov-estimate}, it suffices by \eqref{eq:girsanov-comparison} to show that for every $p\geq1$,
\begin{equation}\label{eq:mixed-block-energy.middle}
\sup_{j\geq-1}\sup_{z\in\mR^{2d}} \Big[\bE_z\Big|\int_0^T\mathcal R_j^xf(t, Z_t)\dif t\Big|^{2p}\Big]^{1/(2p)}\lesssim_{d,\alpha,\beta,T,p} \kappa_f.
\end{equation}
For $0\leq s<t\leq T$, the Markov property gives
\[
\bE_z\!\Big[\Big|\int_s^t\mathcal R_j^xf(r, Z_r)\dif r\Big|\big|\mathcal F_s\Big] \le \sup_{z}\bE_z\!\Big|\int_0^{t-s}\mathcal R_j^xf(s+r, Z_r)\dif r\Big|.
\]
Extending $f(s+\cdot)$ by zero from $[0,t-s]$ to $[0,T]$ and using the John--Nirenberg inequality (see \cite{BLM25}*{Proposition~3.2} for instance), we only need to show \eqref{eq:mixed-block-energy.middle} for $p=1$.

When $j=-1$, it is easy to see that
\begin{equation*}
\sup_{z\in\mR^{2d}} \Big[\bE_z\Big|\int_0^T\mathcal R_{-1}^xf(t, Z_t)\dif t\Big|^{2}\Big]^{1/2}\lesssim_T \|\mathcal R_{-1}^xf\|_{\infty}\lesssim_{\beta,T} \kappa_f.
\end{equation*}
Similarly, for $j=-1$, the integral over $[0,t-s]$ in the second assertion is bounded in $L^2$ by $C(t-s)\kappa_f$.
Thus, it remains to consider $j\ge0$.
We divide the proof into two cases:
$\alpha=0$ and $\alpha>0$.

{\bf Case 1: $\alpha=0$.} By symmetry, we have
\begin{align*}
\Bigl\|\int_0^{T}\mathcal R_j^x f(s, Z_s)\dif s\Bigr\|_{L^2}^2&\leq \int_{[0,T]^2}\bigl|\bE_z\bigl[\mathcal R_j^x f(s, Z_s) \mathcal R_j^x f(t, Z_t)\bigr]\bigr|\dif s\dif t\nonumber\\
    &\le2\int_0^{T}\int_0^{t}\bigl|\bE_z\bigl[\mathcal R_j^x f(s, Z_s)\mathcal R_j^x f(t, Z_t)\bigr]\bigr|\dif s\dif t:=2\int_0^{T}\int_0^{t} J_{j}(s,t)\dif s\dif t.
\end{align*}
By the definition of $C_x^{\beta-1}(C_v^\alpha)$, one sees that
\begin{align}\label{1112:05}
    J_{j}(s,t)\lesssim \|\mathcal R_j^x f\|_\infty^2\lesssim 2^{2(1-\beta)j}\kappa_f^2.
\end{align}
Recall $p_s=p_s(z_1,z_2)$ for the transition kernels from Section~\ref{sec:kinetic-semigroup}. Based on the Markov property, by integration by parts in $x_2$, we have
\[ \begin{aligned}
J_{j}(s,t)&=\left|\iint p_s(z,z_1)p_{t-s}(z_1,z_2)\bigl(\mathcal R_j^x f(s,z_1) \mathcal R_j^x f(t,z_2)\bigr)\dif z_1\dif z_2\right|\\
&=\left|\iint p_s(z,z_1)\Delta_{x_2}p_{t-s}(z_1,z_2)\bigl(\mathcal R_j^x f(s,z_1) \Delta_{x_2}^{-1} \mathcal R_j^x f(t,z_2)\bigr)\dif z_1\dif z_2\right|.
\end{aligned} \]
By \eqref{eq:kinetic-kernel-derivatives}, we obtain
\[
\iint p_s(z,z_1)|\Delta_{x_2}p_{t-s}(z_1,z_2)|\dif z_1\dif z_2 \lesssim (t-s)^{-3} .
\]
Let $\psi\in C_c^\infty(\mR^d\setminus\{0\})$ be equal to $1$ on $\supp\phi_0$. By Young's inequality and a change of variables,
\[
\begin{aligned}
\|\Delta_x^{-1}\mathcal R_j^xf\|_\infty
\lesssim \|\cF_x^{-1}[-|\xi|^{-2}\psi(2^{-j}\xi)]\|_1\|\mathcal R_j^xf\|_\infty=2^{-2j}\|\cF_x^{-1}[-|\xi|^{-2}\psi(\xi)]\|_1\|\mathcal R_j^xf\|_\infty.
\end{aligned}
\]
Hence
\begin{align*}
    J_{j}(s,t)\lesssim (t-s)^{-3}\|\mathcal R^x_jf\|_\infty\|\Delta_x^{-1}\mathcal R_j^xf\|_\infty\lesssim (t-s)^{-3}2^{2(1-\beta)j}2^{-2j}\kappa_f^2.
\end{align*}
 Then, by \eqref{1112:05}, we have
\begin{align*}
    J_{j}(s,t)\lesssim2^{2(1-\beta)j}\bigl[1\wedge(2^{-2j}(t-s)^{-3})\bigr]{ \kappa_f^2},
\end{align*}
where the implicit constant is independent of $s,t$ and $z$. Hence, applying the above estimate to $f(s+\cdot)$ on $[0,t-s]$, we have
\begin{align*}
 \Big\|\int_0^{t-s}\mathcal R_j^xf(s+r,Z_r)\dif r\Big\|_{L^2}^2
 &\lesssim (t-s)2^{2(1-\beta)j}\kappa_f^2
 \int_0^{t-s}\big[1\wedge(2^{-2j}r^{-3})\big]\dif r\\
 &\lesssim(t-s)2^{2(\frac23-\beta)j}\kappa_f^2\lesssim(t-s)\kappa_f^2,
\end{align*}
since $\alpha=0$ implies $\beta\geq2/3$ by \eqref{main:ass}. Taking $s=0$ and $t=T$ gives \eqref{eq:mixed-block-energy.middle} for $p=1$. This completes the proof for $\alpha=0$.

{\bf Case 2: $\alpha>0$}

Fix $z\in\mR^{2d}$ and $r\in(0,T/2]$.  By Minkowski's inequality, one sees that
\begin{equation}\label{eq:dyadic-reduction}\begin{aligned} \Bigl\|\int_r^{2r}\mathcal R_j^x f(s, Z_s)\dif s\Bigr\|_{L^2}\leq\sum_{\ell\geq-1}\Bigl(\int_{[r,2r]^2}\bigl|\bE_z\bigl[\mathcal R_j^x\mathcal R_\ell^v f(s, Z_s) \mathcal R_j^x\mathcal R_\ell^v f(t,Z_t)\bigr]\bigr|\dif s\dif t\Bigr)^{1/2}. \end{aligned}\end{equation}
Fix $j\geq0$, $\ell\geq-1$ and write $g_t:=\mathcal R_j^x\mathcal R_\ell^v f(t)$. By symmetry, we have
\begin{align}\label{1112:03}
    &\quad\int_{[r,2r]^2}\bigl|\bE_z\bigl[\mathcal R_j^x\mathcal R_\ell^v f(s, Z_s) \mathcal R_j^x\mathcal R_\ell^v f(t, Z_t)\bigr]\bigr|\dif s\dif t\nonumber\\
    &\le2\int_r^{2r}\int_r^{t}\bigl|\bE_z\bigl[g_s(Z_s)g_t( Z_t)\bigr]\bigr|\dif s\dif t:=2\int_r^{2r}\int_r^{t} I_{j,\ell}(s,t)\dif s\dif t.
\end{align}
By \eqref{eq:negative-spatial-blocks}, for all $m\in\mN_0$ and $n\in\mathbb N_0$,
\begin{equation}\label{eq:velocity-components} \sup_{t\in[0,T]}\bigl\|\Delta_x^{-1} g_t\bigr\|_\infty\lesssim2^{-(1+\beta)j-\alpha\ell}\kappa_f,\qquad\sup_{t\in[0,T]}\bigl\|\nabla_x^m\nabla_v^n g_t\bigr\|_\infty\lesssim2^{(1-\beta)j-\alpha\ell+mj+n\ell}\kappa_f, \end{equation}
which implies that
\begin{align}\label{1112:00}
    I_{j,\ell}(s,t)\lesssim 2^{2(1-\beta)j-2\alpha\ell}\kappa_f^2.
\end{align}
For $r\le s<t\le 2r$, we set $h:=t-s$, so $0<h\leq r\leq s$. Recall $p_s=p_s(z,z_1)$ and $p_h=p_h(z_1,z_2)$ for the transition kernels from Section~\ref{sec:kinetic-semigroup}. The Markov property and integration by parts in $x_1$ give
\[ \begin{aligned}
I_{j,\ell}(s,t)&=\left|\iint p_s(z,z_1)p_h(z_1,z_2)\bigl(g_s(z_1)\cdot g_t(z_2)\bigr)\dif z_1\dif z_2\right|\\
&=\left|\iint \Delta_{x_1}\bigl(p_s(z,z_1)p_h(z_1,z_2)\bigr)\bigl((\Delta_{x_1}^{-1}g_s)(z_1)\cdot g_t(z_2)\bigr)\dif z_1\dif z_2\right|.
\end{aligned} \]
We now estimate the right hand side in two ways.

On the one hand, we take $q=1$, $n=0$ and $m=0,1,2$, using $i=2$ for $p_s$ and $i=1$ for $p_h$ in \eqref{eq:kinetic-kernel-derivatives} and obtain
\[
\bigl\|\Delta_{x_1}(p_s(z,z_1)p_h(z_1,z_2))\bigr\|_{L^1(\dif z_1\dif z_2)} \lesssim s^{-3}+s^{-3/2}h^{-3/2}+h^{-3} \le(s^{-3/2}+h^{-3/2})^2\lesssim h^{-3}.
\]
We use the first estimate in \eqref{eq:velocity-components} to bound $\Delta_{x_1}^{-1}g_s$ and the second with $(m,n)=(0,0)$ to bound $g_t$. Then, by \eqref{1112:00}, we have
\begin{align}\label{1112:01}
    I_{j,\ell}(s,t)\lesssim2^{2(1-\beta)j-2\alpha\ell}\bigl[1\wedge(2^{-2j}h^{-3})\bigr]{ \kappa_f^2}.
\end{align}

On the other hand, by \eqref{1111:00}, we have
\begin{align*}
\Delta_{x_1}(p_sp_h)&=(\Delta_{x_1}p_s)p_h+2\nabla_{x_1}p_s\cdot\nabla_{x_1}p_h+p_s(\Delta_{x_1}p_h)\\
&=(\Delta_{x_1}p_s)p_h+\frac2h\nabla_{x_1}p_s\cdot(\nabla_{v_1}+\nabla_{v_2})p_h+\frac1{h^2}p_s\bigl(\Delta_{v_1}+2\nabla_{v_1}\cdot\nabla_{v_2}+\Delta_{v_2}\bigr)p_h.
\end{align*}
Substituting this expansion and integrating by parts in $v_1,v_2$ gives
\begin{align*}
I_{j,\ell}(s,t)&=\Big|\iint p_h\Bigl\{ (\Delta_{x_1}p_s)\bigl(\Delta_{x_1}^{-1}g_s\cdot g_t\bigr)-\frac2h(\nabla_{v_1}+\nabla_{v_2})\cdot \bigl[\nabla_{x_1}p_s\bigl(\Delta_{x_1}^{-1}g_s\cdot g_t\bigr)\bigr]\\
&\qquad+\frac1{h^2} \bigl(\Delta_{v_1}+2\nabla_{v_1}\cdot\nabla_{v_2}+\Delta_{v_2}\bigr) \bigl[p_s\bigl(\Delta_{x_1}^{-1}g_s\cdot g_t\bigr)\bigr] \Bigr\}\dif z_1\dif z_2\Big|.
\end{align*}
Then by \eqref{eq:kinetic-kernel-derivatives} and \eqref{eq:velocity-components}, we have
\[ I_{j,\ell}(s,t)\lesssim2^{2(1-\beta)j-2\alpha\ell-2j}\bigl[s^{-3/2}+h^{-1}(s^{-1/2}+2^\ell)\bigr]^2{ \kappa_f^2}. \]
Since $h\leq r\leq s$, it becomes
\begin{equation}\label{eq:two-time-bound} I_{j,\ell}(s,t)\lesssim2^{2(1-\beta)j-2\alpha\ell}\Bigl[1\wedge\frac{(r^{-1/2}+2^\ell)^2}{2^{2j}h^2}\Bigr]{\kappa_f^2}. \end{equation}
Taking the minimum of the two bounds and integrating in $h$, by a change of variable, we have
\begin{align*}
    \int_0^r\min\Bigl\{1,\frac{(r^{-1/2}+2^\ell)^2}{2^{2j}h^2},\frac1{2^{2j}h^3}\Bigr\}\dif h&\le \min\Big\{\int_0^r\Bigl[1\wedge\frac{(r^{-1/2}+2^\ell)^2}{2^{2j}h^2}\Bigr]\dif h, \int_0^r\Bigl[1\wedge\frac1{2^{2j}h^3}\Bigr]\dif h\Big\}\\
    &\lesssim \min\{2^{-j}(r^{-1/2}+2^{\ell}),2^{-2j/3}\}.
\end{align*}
Hence, based on \eqref{eq:dyadic-reduction} and \eqref{1112:03}, by \eqref{1112:01} and \eqref{eq:two-time-bound}, we have
\begin{align*}
\Bigl\|\int_r^{2r}\mathcal R_j^x\mathcal R_\ell^v f(s, Z_s)\dif s\Bigr\|_{L^2}&\lesssim r^{1/2}2^{(1-\beta)j-\alpha\ell}\kappa_f\min\bigl\{2^{-j/2}(r^{-1/2}+2^\ell)^{1/2},2^{-j/3}\bigr\}\\
&\lesssim r^{1/2}2^{(1-\beta)j-\alpha\ell}\kappa_f\big\{\bigl( [2^{-j/2}r^{-1/4}]\wedge 2^{-j/3}\bigr)+(2^{-j/2+\ell/2})\wedge 2^{-j/3}\big\}\\
&\lesssim r^{1/4}2^{(\frac12-\beta)j-\alpha\ell}\kappa_f+r^{1/2}2^{(1-\beta)j-\alpha\ell}\kappa_f\big[(2^{-j/2+\ell/2})\wedge 2^{-j/3}\big],
\end{align*}
which implies that
\begin{align*}
   \sum_\ell \Bigl\|\int_r^{2r}\mathcal R_j^x\mathcal R_\ell^v f(s, Z_s)\dif s\Bigr\|_{L^2}\lesssim r^{1/4}\kappa_f +r^{1/2}2^{(1-\beta)j}\kappa_f\sum_\ell 2^{-\alpha\ell}\big[(2^{-j/2+\ell/2})\wedge 2^{-j/3}\big].
\end{align*}
We note that
\begin{align*}
   A_j:= \sum_\ell 2^{-\alpha\ell}\big[(2^{-j/2+\ell/2})\wedge 2^{-j/3}\big]&=\sum_{\ell\le j/3} 2^{-\alpha\ell}2^{-j/2+\ell/2}+\sum_{\ell>j/3} 2^{-\alpha\ell}2^{-j/3},
\end{align*}
which implies that
\begin{align*}
    A_j\lesssim \begin{cases}2^{-(\frac13+\frac\alpha3)j},&0<\alpha<1/2,\\
(j+2)2^{-j/2},&\alpha=1/2,\\
2^{-j/2},&1/2<\alpha<1.\end{cases}
\end{align*}
Thus, for $\alpha\ne1/2$, we have
\begin{align*}
  \Big\|\int_r^{2r}\mathcal R_j^x f(s, Z_s)\dif s\Bigr\|_{L^2}&\le \sum_\ell \Bigl\|\int_r^{2r}\mathcal R_j^x\mathcal R_\ell^v f(s, Z_s)\dif s\Bigr\|_{L^2}\\
  &\lesssim r^{1/4}\kappa_f +r^{1/2}2^{(1-\beta)j}2^{-\frac{1+\alpha\wedge(1/2)}3j}\kappa_f\lesssim (r^{1/4}+r^{1/2})\kappa_f,
\end{align*}
provided that
$$
1-\beta-\tfrac{1+\alpha\wedge(1/2)}3=\tfrac{2-3\beta-\alpha\wedge(1/2)}{3}\le0,
$$
since $\beta\ge\frac12$ and $3\beta+\alpha\ge2$. When $\alpha=1/2$ and $\beta>1/2$, we have
\[
r^{1/2}2^{(1-\beta)j}A_j\lesssim r^{1/2}(j+2)2^{(1/2-\beta)j}\lesssim_\beta r^{1/2}.
\]
Hence the same bound holds in this case.

Thus, for $(\alpha,\beta)\neq(1/2,1/2)$, partitioning $(0,T]$ into $I_m=(T2^{-m-1},T2^{-m}]$, we obtain
\begin{align*}
\Bigl\|\int_0^T\mathcal R_j^x f(s, Z_s)\dif s\Bigr\|_{L^2}\lesssim {\kappa_f}\sum_{m\geq0}\bigl(|I_m|^{1/4}+|I_m|^{1/2}\bigr)\lesssim_T \kappa_f.
\end{align*}
This proves \eqref{eq:mixed-block-energy.middle}.

Finally, by \eqref{main:ass} and the above estimates for $A_j$, we have $2^{(1-\beta)j}A_j\lesssim j+2$ for $\alpha>0$. Thus, replacing $f$ by $f(s+\cdot)$, we obtain, for $0<r\leq(t-s)/2$,
\[
 \Big\|\int_r^{2r}\mathcal R_j^xf(s+h,Z_h)\dif h\Big\|_{L^2}
 \lesssim \big(r^{1/4}+(j+2)r^{1/2}\big)\kappa_f.
\]
Summing over $r=2^{-m-1}(t-s)$, $m\geq0$, and using $t-s\leq T$, we obtain the desired estimate.
\end{proof}

\begin{corollary}\label{lem:mixed-block-energy}
Suppose that $(\alpha,\beta)$ satisfy \eqref{main:ass}.
Let $f\in L^\infty([0,T];C_x^\beta(C_v^\alpha))$ and $\lambda\geq0$.
Then for every $0\leq s<t\leq T$ and $j\geq-1$,
\[
 \sup_z\bE_z\int_0^{t-s}
 |\nabla_x\nabla_v\mathcal R_j^x(\mathcal I_\lambda f)(s+r,Z_r)|^2\dif r
 \lesssim_{d,\alpha,\beta,T}(1+\lambda)^2\big(1+(j+2)^2(t-s)\big)\|f\|_{\beta,\alpha}^2.
\]
Moreover, if $(\alpha,\beta)\neq(1/2,1/2)$, then for every $1\leq p<\infty$,

\begin{equation}\label{eq:mixed-block-energy}
\sup_{j\geq-1}\sup_z
\Big[\bE_z\Big(\int_0^T|\nabla_x\nabla_v\mathcal R_j^x(\mathcal I_\lambda f)(t,\mathsf Z_t)|^2\dif t\Big)^p\Big]^{1/p}
\lesssim_{d,\alpha,\beta,T,c_0,p} (1+\lambda)^2\|f\|_{\beta,\alpha}^2.
\end{equation}
\end{corollary}
\begin{proof}
By Bernstein's inequality, $\|\nabla_xf\|_{\beta-1,\alpha}\lesssim\|f\|_{\beta,\alpha}$. Thus, by Lemma~\ref{lem:Krylov}, we have
\begin{equation}\label{eq:terminal-estimate}
 \sup_z\Big[\bE_z\Big|\int_0^{t-s}\nabla_x\mathcal R_j^xf(s+r,Z_r)\dif r\Big|^2\Big]^{1/2}
 \lesssim \big(1+(j+2)(t-s)^{1/2}\big)\|f\|_{\beta,\alpha}.
\end{equation}
Now for simplicity, we set $u:=\mathcal I_\lambda f$. Taking $m=1$, $n=\beta_1=\alpha=0$ and $\beta_2=\beta$ in 
Lemma~\ref{lem:resolvent-estimates} and using the uniform 
$L^\infty$-bound for $\mathcal R_j^x$, we have
\begin{equation}\label{eq:block-corrector-gradient}
\sup_{j\geq-1}\sup_{t\leq T}
\|\nabla_x\mathcal R_j^xu(t)\|_\infty
\lesssim_{d,\beta,T}\|f\|_{\beta,\alpha}.
\end{equation}

Applying the generalized It\^o formula to $\nabla_x\mathcal R_j^xu(s+r,Z_r)$ for $0\leq r\leq t-s$, we obtain
\begin{equation}\label{eq:block-poisson-identity}
\begin{aligned}
 &\int_0^{t-s}\nabla_x\nabla_v\mathcal R_j^xu(s+r,Z_r)\dif W_r\\
 &\quad=\nabla_x\mathcal R_j^xu(t,Z_{t-s})-\nabla_x\mathcal R_j^xu(s,z)
 +\int_0^{t-s}\nabla_x\mathcal R_j^x(f-\lambda u)(s+r,Z_r)\dif r.
\end{aligned}
\end{equation}
For each fixed $j$, this identity follows by smooth approximation of $\nabla_x\mathcal R_j^xf$ in the resolvent formula, since the source is bounded and the velocity gradient estimate in \eqref{ep:gaussian-lp} has an integrable singularity of order $1/2$.
By It\^o's isometry, \eqref{eq:terminal-estimate} and \eqref{eq:block-corrector-gradient}, we obtain the first assertion.

By \eqref{eq:girsanov-comparison}, it suffices to prove \eqref{eq:mixed-block-energy} for the Gaussian process $Z$ and every $1\leq p<\infty$. We take $s=0$ and $t=T$ in \eqref{eq:block-poisson-identity} and recall that $u(T)=0$. By the BDG inequality, we have
\[
\begin{aligned}
&\Big[\bE_z\Big(\int_0^T
|\nabla_x\nabla_v\mathcal R_j^xu(t,Z_t)|^2\dif t
\Big)^p\Big]^{1/(2p)}\\
&\quad\lesssim_{p,T}
\Big[\bE_z\Big|\int_0^T\nabla_x\mathcal R_j^xf(t,Z_t)
\dif t\Big|^{2p}\Big]^{1/(2p)}
+(1+\lambda)\sup_{t\leq T}
\|\nabla_x\mathcal R_j^xu(t)\|_\infty\\
&\quad\lesssim_{d,\alpha,\beta,T,p} (1+\lambda)\|f\|_{\beta,\alpha},
\end{aligned}
\]
where we used \eqref{eq:krylov-estimate} with zero drift and \eqref{eq:block-corrector-gradient} in the last step. This completes the proof.
\end{proof}

\subsection{Proof of Theorem \ref{thm:main}}\label{sec:proof-main}
\begin{proof}[Proof of Theorem~\ref{thm:main}]
Since $b$ is bounded, weak existence and uniqueness in law are well known (see, for instance, \cites{CdRM22,RZ25}). Thus, by the Yamada--Watanabe theorem \cite{YW71}, it remains to prove pathwise uniqueness. Fix $T<\infty$ and let $Z^1,Z^2$ be two solutions to the kinetic SDE \eqref{eq:sde} with the same initial point and Brownian motion. Set
\[
(\xi_t,\eta_t):=Z_t^1-Z_t^2=(X_t^1-X_t^2,V_t^1-V_t^2).
\]
We recall the Zvonkin transform $\Phi$ constructed in Section~\ref{sec:Z} and denote $(\wt\xi_t,\wt\eta_t):=\Phi_t(Z_t^1)-\Phi_t(Z_t^2)$. That is,
\[
\wt\xi_t=\xi_t,\qquad \wt\eta_t=\eta_t+u(t,Z_t^1)-u(t,Z_t^2).
\]
We note that by \eqref{ep:corrector-bounds}, \begin{equation}\label{ep:inverse-velocity}
\begin{gathered}
|\eta_t|\leq2|\wt\eta_t| +2\Big(\sup_{s\leq T}\|\nabla_xu(s)\|_\infty\Big)|\xi_t|, \qquad |\lambda(\wt\eta_t-\eta_t)|\lesssim|\xi_t|+|\wt\eta_t|.
\end{gathered}
\end{equation}
Then by the generalized It\^o formula (cf.\ \cite{Zhang18}), we have
\[
\dif\wt\xi_t=\eta_t\dif t,\qquad \dif\wt\eta_t=\lambda(\wt\eta_t-\eta_t)\dif t+\Sigma_t\dif W_t, \qquad \Sigma_t:=\nabla_vu(t,Z_t^1)-\nabla_vu(t,Z_t^2).
\]
Now we estimate $\Sigma_t$.
Fix $N\geq1$ and set $F_N:=\nabla_vS_{N+1}^xu$.
By \eqref{ep:corrector-bounds} and \eqref{1121:00},
\begin{align*}
    \|F_N-\nabla_v u\|_\infty\lesssim 2^{-\beta N}\|\nabla_v u\|_{\beta,0}\lesssim 2^{-\beta N}.
\end{align*}
Hence, we have
\begin{equation}\label{ep:cutoff-difference}
\begin{aligned}
|\Sigma_t|^2
 &\leq 2|F_N(t,Z_t^1)-F_N(t,Z_t^2)|^2+C2^{-2\beta N}\\
 &\leq C|\xi_t|^2\int_0^1|\nabla_xF_N(t,Z_t^\theta)|^2\dif\theta
    +C|\eta_t|^2\int_0^1|\nabla_vF_N(t,Z_t^\theta)|^2\dif\theta+C2^{-2\beta N},
\end{aligned}
\end{equation}
where $Z^\theta_t:=(1-\theta)Z^2_t+\theta Z^1_t$.

Next, we define
\[
E_t:=|\xi_t|^2+N^{-2}|\wt\eta_t|^2.
\]
By It\^o's formula, we have
\[
\begin{aligned}
\dif E_t =2(\xi_t\cdot\eta_t)\dif t +N^{-2}\bigl[2\lambda\wt\eta_t\cdot(\wt\eta_t-\eta_t)+|\Sigma_t|^2\bigr]\dif t+2N^{-2}\wt\eta_t\cdot(\Sigma_t\dif W_t).
\end{aligned}
\]
By \eqref{ep:inverse-velocity}, \eqref{ep:cutoff-difference} and the inequality $2|\xi_t||\wt\eta_t|\leq NE_t$, we obtain
\begin{equation}\label{ep:cutoff-energy}
\dif E_t\leq  E_t\dif A_N(t)+CN^{-2}2^{-2\beta N}\dif t +2N^{-2}\wt\eta_t\cdot(\Sigma_t\dif W_t),
\end{equation}
where
\[
 A_N(t):=CNt+C\int_0^t\int_0^1
 \big(N^{-2}|\nabla_xF_N(r,Z_r^\theta)|^2+|\nabla_vF_N(r,Z_r^\theta)|^2\big)\dif\theta\dif r.
\]

Now we estimate $A_N(t)-A_N(s)$ for $0\leq s<t\leq T$. Let $f:=b+b\cdot\nabla_v u$. Since $u=\mathcal I_\lambda f$, by \eqref{ep:corrector-source-bound} and Corollary~\ref{lem:mixed-block-energy}, for every $j\geq-1$, we have
\[
 \sup_z\bE_z\int_0^{t-s}|\nabla_x\nabla_v\mathcal R_j^xu(s+r,Z_r)|^2\dif r
 \lesssim 1+(j+2)^2(t-s).
\]
We note that $\nabla_xF_N=\sum_{j=-1}^N\nabla_x\nabla_v\mathcal R_j^xu$, which implies that
\[
\begin{aligned}
 |\nabla_xF_N|^2
 &=\Big(\sum_{j=-1}^N\nabla_x\nabla_v\mathcal R_j^xu\Big)
 \cdot\Big(\sum_{k=-1}^N\nabla_x\nabla_v\mathcal R_k^xu\Big)\\
 &=\sum_{j,k=-1}^N
 \nabla_x\nabla_v\mathcal R_j^xu\cdot\nabla_x\nabla_v\mathcal R_k^xu.
\end{aligned}
\]
Thus,
\begin{align*}
 &\sup_z\bE_z\int_0^{t-s}|\nabla_xF_N(s+r,Z_r)|^2\dif r\\
 &\quad\leq\sum_{|j-k|\leq3}\sup_z\int_0^{t-s}
 \Big|\bE_z\big[\nabla_x\nabla_v\mathcal R_j^xu(s+r,Z_r)\cdot
 \nabla_x\nabla_v\mathcal R_k^xu(s+r,Z_r)\big]\Big|\dif r\\
 &\qquad+2\sum_{j\geq k+4}\sup_z\int_0^{t-s}
 \Big|\bE_z\big[\nabla_x\nabla_v\mathcal R_j^xu(s+r,Z_r)\cdot
 \nabla_x\nabla_v\mathcal R_k^xu(s+r,Z_r)\big]\Big|\dif r=:I_1+I_2.
\end{align*}
By the Cauchy--Schwarz inequality and symmetry, we have
\[
\begin{aligned}
 I_1
 &\leq\sum_{|j-k|\leq3}\sup_z\bE_z\int_0^{t-s}
 |\nabla_x\nabla_v\mathcal R_j^xu(s+r,Z_r)|^2\dif r\\
 &\lesssim\sum_{j=-1}^N\big(1+(j+2)^2(t-s)\big)\lesssim N+N^3(t-s).
\end{aligned}
\]
Now we estimate $I_2$. Since $\beta\geq1/2$, it follows from \eqref{ep:corrector-source-bound} that $\|f\|_{1/2,0}\lesssim\|f\|_{\beta,0}\lesssim1$.
Taking $m=0$, $n=1$, $\beta_1=3/4$, $\beta_2=1/2$ and $\alpha=0$ in Lemma~\ref{lem:resolvent-estimates}, we have $\rho=7/4<2$. Thus, by Bernstein's inequality,
\[
 \|\nabla_x\nabla_v\mathcal R_j^xu\|_\infty
 \lesssim 2^{j/4}\|\nabla_vu\|_{3/4,0}\lesssim 2^{j/4},\qquad j\geq-1.
\]
For $j\geq k+4$, the spatial Fourier transform of
$\nabla_x\nabla_v\mathcal R_j^xu\cdot\nabla_x\nabla_v\mathcal R_k^xu$
is supported in $\{2^{j-1}\leq|\xi|\leq 2^{j+3}\}$.
Thus, recalling \eqref{wtR} and noting that
\[
 \widetilde{\mathcal R}_j^x\big(\nabla_x\nabla_v\mathcal R_j^xu\cdot\nabla_x\nabla_v\mathcal R_k^xu\big)
 =\nabla_x\nabla_v\mathcal R_j^xu\cdot\nabla_x\nabla_v\mathcal R_k^xu,
\]
we apply \eqref{eq:spatial-block-smoothing} with $n=0$ and $\gamma=0,2$ to obtain
\begin{align*}
 &\Big|\bE_z\big[\nabla_x\nabla_v\mathcal R_j^xu(s+r,Z_r)\cdot
                  \nabla_x\nabla_v\mathcal R_k^xu(s+r,Z_r)\big]\Big|\\
 &\quad=\Big|\widetilde{\mathcal R}_j^x P_r\big[(\nabla_x\nabla_v\mathcal R_j^xu\cdot\nabla_x\nabla_v\mathcal R_k^xu)(s+r,\cdot)\big](z)\Big|\\
 &\quad\lesssim\big[1\wedge(2^{-2j}r^{-3})\big]
 \|\nabla_x\nabla_v\mathcal R_j^xu\|_\infty\|\nabla_x\nabla_v\mathcal R_k^xu\|_\infty\\
 &\quad\lesssim 2^{(j+k)/4}\big[1\wedge(2^{-2j}r^{-3})\big].
\end{align*}
Therefore, we have
\[
 I_2\lesssim\sum_{j=3}^N\sum_{k=-1}^{j-4}2^{(j+k)/4}\int_0^{t-s}\big[1\wedge(2^{-2j}r^{-3})\big]\dif r
 \lesssim\sum_{j=3}^\infty 2^{j/2}2^{-2j/3}<\infty.
\]
Combining the estimates for $I_1$ and $I_2$, we obtain
\[
 \sup_z\bE_z\int_0^{t-s}|\nabla_xF_N(s+r,Z_r)|^2\dif r
 \lesssim N+N^3(t-s).
\]
By the Markov property, for $s\leq h<t$, we have
\[
 \bE_z\Big[\int_h^t|\nabla_xF_N(r,Z_r)|^2\dif r\,\Big|\,\mathcal F_h\Big]
 \lesssim N+N^3(t-h)\leq N+N^3(t-s).
\]
By the John--Nirenberg inequality (see \cite{BLM25}*{Proposition~3.2}), we have
\[
 \sup_z\Big[\bE_z\Big(\int_s^t|\nabla_xF_N(r,Z_r)|^2\dif r\Big)^4\Big]^{1/4}
 \lesssim N+N^3(t-s).
\]
Since the velocity drift of $Z^\theta$ is bounded by $\|b\|_\infty$ uniformly in $\theta$, it follows from \eqref{eq:girsanov-comparison} with $p=2$ that
\begin{equation}\label{ep:cutoff-mixed-occupation}
 \sup_{\theta\in[0,1]}\Big\|\int_s^t|\nabla_x F_N(r,Z_r^\theta)|^2\dif r\Big\|_{L^2(\Omega)}
 \lesssim N+N^3(t-s).
\end{equation}
Moreover, since $S_{N+1}^x$ commutes with $\mathcal I_\lambda$, it follows from \eqref{eq:velocity-energy} with $p=2$ that
\begin{equation}\label{ep:cutoff-velocity-occupation}
 \sup_{\theta\in[0,1]}\Big\|\int_s^t|\nabla_v F_N(r,Z_r^\theta)|^2\dif r\Big\|_{L^2(\Omega)}
 \lesssim\|S_{N+1}^xf\|_\infty^2\lesssim 1.
\end{equation}
Therefore, by Minkowski's inequality, \eqref{ep:cutoff-mixed-occupation} and \eqref{ep:cutoff-velocity-occupation}, we have
\[
 \|A_N(t)-A_N(s)\|_{L^2(\Omega)}
 \lesssim N(t-s)+N^{-2}\big(N+N^3(t-s)\big)+1
 \lesssim N(t-s)+1.
\]

On the event $\{Z_s^1=Z_s^2\}\in\mathcal F_s$, we have $E_s=0$. Thus, multiplying \eqref{ep:cutoff-energy} by $e^{A_N(s)-A_N(r)}$ at time $r$, integrating over $[s,t]$ and taking expectations, we obtain
\[
 \bE\big[\mathbf1_{\{Z_s^1=Z_s^2\}}e^{A_N(s)-A_N(t)}E_t\big]
 \lesssim (t-s)N^{-2}2^{-2\beta N}.
\]

Noting that
\[
 E_t=|\xi_t|^2+N^{-2}|\wt\eta_t|^2
 \geq N^{-2}\big(|\wt\xi_t|^2+|\wt\eta_t|^2\big),
\]
by Chebyshev's inequality, we obtain for any $r>0$,
\[
\begin{aligned}
 &\bP\big(Z_s^1=Z_s^2,\ |\wt\xi_t|^2+|\wt\eta_t|^2>r\big)\\
 &\quad\leq\bP\big(A_N(t)-A_N(s)>\beta N\log 2\big)
 +\frac{N^2 2^{\beta N}}{r}\bE\big[\mathbf1_{\{Z_s^1=Z_s^2\}}e^{A_N(s)-A_N(t)}E_t\big]\\
 &\quad\lesssim (t-s+N^{-1})^2+r^{-1}(t-s)2^{-\beta N}.
\end{aligned}
\]
Therefore, letting $N\to\infty$ and then $r\to0$, we deduce from the invertibility of $\Phi_t$ that
\[
 \bP\big(Z_s^1=Z_s^2,\ Z_t^1\neq Z_t^2\big)\lesssim (t-s)^2.
\]
Finally, we fix $t\in(0,T]$ and divide $[0,t]$ into $m$ equal subintervals. Since $Z_0^1=Z_0^2$, we have
\[
 \bP(Z_t^1\neq Z_t^2)
 \leq\sum_{k=1}^m\bP\big(Z_{(k-1)t/m}^1=Z_{(k-1)t/m}^2,\ Z_{kt/m}^1\neq Z_{kt/m}^2\big)
 \lesssim m(t/m)^2\longrightarrow0
\]
as $m\to\infty$. By continuity, $Z^1=Z^2$ on $[0,T]$ almost surely. This completes the proof.
\end{proof}

\par

\medskip
\noindent\textbf{Declaration of AI usage:} The authors developed the main ideas and methods of this paper, drawing on their earlier work. An AI model assisted in deriving and refining some of the estimates and in improving the exposition. The authors take full responsibility for the entire manuscript.
\par

\endgroup
\end{document}